\documentclass[reqno,12pt]{amsart}

\usepackage{amsmath, epsfig, cite,  setspace}
\usepackage{amssymb}
\usepackage{amsfonts}
\usepackage{latexsym}
\usepackage{amsthm}
\numberwithin{equation}{section}
\makeatletter
\renewcommand{\@seccntformat}[1]{{\csname the#1\endcsname}.\hspace{.5em}}
\makeatother

\newtheorem{thm}{Theorem}[section]

\newtheorem{cor}[thm]{Corollary}

\newtheorem{lem}[thm]{Lemma}

\numberwithin{equation}{section}

\begin{document}
\title[$q$-Supercongruences]{$q$-Supercongruences arising from the $q$-Pfaff-Saalsch\"utz summation}

\author{Long Li*}
\address{School of Mathematics and Statistics, Huaiyin Normal University, Huai'an 223300, Jiangsu, People's Republic of China}
\email{lli@hytc.edu.cn}

\thanks{The first author was partially supported by the Qinglan Project of Jiangsu Province of China [2025].}

\author{Juan Tan}
\address{School of Mathematics and Statistics, Huaiyin Normal University, Huai'an 223300, Jiangsu, People's Republic of China}
\email{jtan2026@163.com}
\thanks{*Corresponding author.}

\subjclass[2020]{Primary  33D15, 11A07, 11B65}

\date{\today}


\keywords{$q$-supercongruences; supercongruences; basic hypergeometric series; $q$-Pfaff–Saalschütz summation; creative microscoping;
Chinese remainder theorem for coprime polynomials.}

\begin{abstract}
We present a new $q$-supercongruence for a truncated ${}_3\phi_2$ series modulo the cube of a cyclotomic polynomial, which generalizes the result of Guo and Wu. Our proof relies mainly on the ``creative-microscoping'' method devised by Guo and Zudilin, the Chinese remainder theorem for coprime  polynomials and $q$-Pfaff-Saalsch\"utz summation.  As a conclusion, we obtain the following result: for any prime $p\equiv 1\pmod 4$ and nonnegative integer $s\leq (p-1)/4$,
\begin{align*}&\sum_{k=s}^{p-s-1}
\frac{(\frac{1}{4})_k^2(\frac{1}{2})_k }{(k-s)!(k+s)!k!}\\&\equiv
\frac{(\frac{1}{4})_s^2(\frac{1}{2})_s(\frac{1}{2})_{(p-1)/4-s}
(\frac{1}{2}+s)_{(p-1)/4-s}}
{(1)_{(p-1)/4+s}(1)_{(p-1)/4}}\biggl(1+p^{2}\sum_{j=1}^{(p-1)/2-s} \frac{1}{(4s - 1+4j)^2}\biggr)\pmod {p^3},
\end{align*}
where $(x)_0 = 1$ and $(x)_k= x(x+1)\cdots(x+k-1)$ for $k\geq 1$.
\end{abstract}

\maketitle

\section{Introduction}
In 1997, Van Hamme \cite{Hamme} derived the following supercongruence: for any odd prime $p$,
\begin{equation}\label{eq:H2}
\sum_{k=0}^{(p-1)/2}\frac{\bigl(\tfrac12\bigr)_k^3}{(k!)^3}
\equiv
\begin{cases}
-\Gamma_p\bigl(\tfrac14\bigr)^4 \pmod{p^2}, & \text{if } p\equiv 1 \pmod{4},\\[4pt]
0 \pmod{p^2}, & \text{if } p\equiv 3 \pmod{4},
\end{cases}
\end{equation}
(tagged (H.2) in his list), where $(a)_n = a(a+1)\cdots(a+n-1)$ denotes the Pochhammer symbol and $\Gamma_p(x)$ is the Morita's $p$-adic Gamma function \cite{Morita}. what follows, $p$ always stands for an odd prime. Many generalizations of \eqref{eq:H2} can be found in the literature. As an example, Long and Ramakrishna \cite{LongRamakrishna} gave the following strengthened version modulo \(p^3\):
\begin{equation*}\label{eq:LR}
\sum_{k=0}^{(p-1)/2}\frac{\bigl(\tfrac12\bigr)_k^3}{(k!)^3}
\equiv
\begin{cases}
-\Gamma_p\bigl(\tfrac14\bigr)^4 \pmod{p^3}, & \text{if } p\equiv 1 \pmod{4},\\[6pt]
-\dfrac{p^2}{16}\,\Gamma_p\bigl(\tfrac14\bigr)^4 \pmod{p^3}, & \text{if } p\equiv 3 \pmod{4}.
\end{cases}
\end{equation*}
 Since Guo and Zudilin \cite{GuoZu} introduced the creative microscoping method, research on $q$-supercongruences has attracted considerable attention in recent years. In \cite{GuoZu1}, they also applied this approach to obtain a $q$-analogue of \eqref{eq:H2}: modulo $\Phi_n(q)^2$,
\begin{equation}\label{eq:GZ}\sum_{k=0}^{(n-1)/2}\frac{(q;q^2)_k^2 (q^2;q^4)_k}{(q^2;q^2)_k^2 (q^4;q^4)_k}q^{2k}
\equiv
\begin{cases}
\dfrac{(q^2;q^4)_{(n-1)/4}^2}{(q^4;q^4)_{(n-1)/4}^2}q^{(n-1)/2}
& \text{if } n\equiv 1 \pmod 4,\\
0
& \text{if } n\equiv 3 \pmod 4.
\end{cases}
\end{equation}

We now recall the classical $q$-series notation. Throughout this paper, $(a;q)_n = (1-a)(1-aq)\cdots(1-aq^{n-1})$ stands for the $q$-shifted factorial. We also adopt the shorthand notation
\[
(x_1,x_2,\dots,x_m;q)_n = (x_1;q)_n (x_2;q)_n \cdots (x_m;q)_n.
\]
Furthermore, the $q$-integer is defined by $[n]=(1-q^n)/(1-q)$, and $\Phi_n(q)$ denotes the $n$-th cyclotomic polynomial in $q$, given by
\[
\Phi_n(q)=\prod_{\substack{1\le k\le n\\ \gcd(n,k)=1}} (q-\zeta^k),
\]
where $\zeta$ is a primitive $n$-th root of unity.

By a more refined application of the creative microscoping method, Guo \cite{Guo} obtained a further generalization of \eqref{eq:GZ} in the case $n\equiv 3\pmod{4}$:
\[
\sum_{k=0}^{(n-1)/2}
\frac{(q;q^2)_k^2 (q^2;q^4)_k}{(q^2;q^2)_k^2 (q^4;q^4)_k} q^{2k}
\equiv
[n]\frac{(q^3;q^4)_{(n-1)/2}}{(q^5;q^4)_{(n-1)/2}}
\pmod{\Phi_n(q)^3}.
\]

At the same time, Wei \cite{Wei1} established a generalization of \eqref{eq:GZ} for $n\equiv 1\pmod{4}$ case:
\begin{align*}
&\sum_{k=0}^{(n-1)/2}
\frac{(q;q^2)_k^2 (q^2;q^4)_k}{(q^2;q^2)_k^2 (q^4;q^4)_k} q^{2k}\\
&\equiv
\frac{(q^2;q^4)_{(n-1)/4}}{(q^4;q^4)_{(n-1)/4}^2} q^{(n-1)/2}
\left\{
1 + 2[n]^2 \sum_{k=1}^{(n-1)/4} \frac{q^{4k-2}}{[4k-2]^2}
\right\}
\pmod{\Phi_n(q)^3},
\end{align*}
while Wang \cite{WangResults} provided another extension of \eqref{eq:GZ} for $n\equiv 1\pmod{4}$ case.

Guo and Wu \cite{GuoWu} proved that for any positive integer $n$ with $n\equiv 1 \pmod{4}$, modulo $\Phi_n(q)^3$,
\begin{equation}\label{eq:GuoWu1}
\sum_{k=0}^{n-1}
\frac{(q;q^4)_k^2 (q^2;q^4)_k q^{4k}}{(q^4;q^4)_k^3}
\equiv
\frac{(q^2;q^4)_{(n-1)/4}^2}{(q^4;q^4)_{(n-1)/4}^2}
q^{(n-1)/2}
\left\{
1 + [n]^2 \sum_{k=1}^{(n-1)/2}
\frac{q^{4k-1}}{[4k-1]^2}
\right\},
\end{equation}
and for any positive integer $n$ with $n\equiv 3\pmod 4$, modulo $\Phi_n(q)^3$,
\begin{equation}\label{eq:GuoWu2}\sum_{k=0}^{n-1}
\frac{(q;q^4)_k^2 (q^2;q^4)_k q^{4k}}{(q^4;q^4)_k^3}
\equiv
\frac{(q^2;q^4)_{(3n-1)/4}^2}{(q^4;q^4)_{(3n-1)/4}^2}
q^{(3n-1)/2}+9\frac{(q^3,q^3;q^4)_{(n-1)/2}}{(q^4,q^2;q^4)_{(n-1)/2}}.
\end{equation}

In this paper, we first present the following generalization of \eqref{eq:GuoWu1}.
\begin{thm}\label{thm1} Let $n,s$ be positive integers such that $n\equiv 1\pmod 4$ and $0\leq s\leq (n-1)/4$. Then, modulo $\Phi_n(q)^3$,
\begin{align}
&\sum_{k=s}^{n-s-1}
\frac{(q,q^4)_k^2(q^2;q^4)_k q^{4k}}{(q^4;q^4)_{k-s}(q^4;q^4)_{k+s}(q^4;q^4)_k}\nonumber\\
&\equiv
\frac{(q;q^4)_s^2(q^2;q^4)_s(q^2,q^{2+4s};q^4)_{(n-1)/4-s}}{(q^4;q^4)_{(n-1)/4+s}
(q^4;q^4)_{(n-1)/4}}q^A\biggl(1+[n]^2\sum_{j=1}^{(n-1)/2-s} \frac{q^{4s-1+4j}}{[4s - 1+4j]^2}\biggr),\label{eq:main1}
\end{align}
where $A=4s+(4s+2)((n-1)/4-s)$.
\end{thm}

Upon setting $n=p$ to be a prime power and taking the limit $q\to 1$ in \eqref{eq:main1}, we get the following supercongruence.

\begin{cor} Let $p$ be a prime $p\equiv 1\pmod 4$ and $0\leq s\leq (p-1)/4$. Then, modulo $p^3$,
\begin{align*}&\sum_{k=s}^{p-s-1}
\frac{(\frac{1}{4})_k^2(\frac{1}{2})_k }{(k-s)!(k+s)!k!}\\&\equiv
\frac{(\frac{1}{4})_s^2(\frac{1}{2})_s(\frac{1}{2})_{(p-1)/4-s}
(\frac{1}{2}+s)_{(p-1)/4-s}}
{(1)_{(p-1)/4+s}(1)_{(p-1)/4}}\biggl(1+p^{2}\sum_{j=1}^{(p-1)/2-s} \frac{1}{(4s - 1+4j)^2}\biggr).
\end{align*}
\end{cor}

The second goal of this paper is to give a generalization of \eqref{eq:GuoWu2} as follows.

\begin{thm}\label{thm2} Let $n,s$ be positive integers such that $n\equiv 3\pmod 4$ and $0\leq s\leq (n-3)/4$. Then, modulo $\Phi_n(q)^3$,
\begin{align}
&\sum_{k=s}^{n-s-1}
\frac{(q,q^4)_k^2(q^2;q^4)_k q^{4k}}{(q^4;q^4)_{k-s}(q^4;q^4)_{k+s}(q^4;q^4)_k}\nonumber\\
&\quad\equiv \frac{(q;q^4)_s^2(q^2;q^4)_{s} (q^2,q^{2+4s};q^4)_{(3n-1)/4-s}q^B}
{(q^4;q^4)_{(3n-1)/4+s}(q^4;q^4)_{(3n-1)/4}}\nonumber\\&\quad\quad
+9\frac{(q;q^4)_s^2(q^2;q^4)_{s}(q^{3+4s};q^4)_{(n-1)/2-s}^2 q^{4s}}{(q^4;q^4)_{(n-1)/2+s}(q^4;q^4)_s(q^2;q^4)_{(n-1)/2-s}},
\end{align}\label{eq:main2}
where $B=4s+(4s+2)((3n-1)/4-s)$.
\end{thm}

Upon letting $n=p$ to be a prime power and taking the limit $q\to 1$ in \eqref{eq:main2}, we arrive at the following supercongruence.

\begin{cor} Let $p$ be a prime with $p\equiv 3\pmod 4$ and $0\leq s\leq (p-3)/4$. Then, modulo $p^3$,
\begin{align*}&\sum_{k=s}^{p-s-1}
\frac{(\frac{1}{4})_k^2(\frac{1}{2})_k }{(k-s)!(k+s)!k!}\\&\equiv
\frac{(\frac{1}{4})_s^2(\frac{1}{2})_s
(\frac{1}{2})_{(3p-1)/4-s}(\frac{1}{2}+s)_{(3p-1)/4-s}}
{(1)_{(3p-1)/4+s}(1)_{(3p-1)/4}}+9\frac{(\frac{1}{4})_s^2(\frac{1}{2})_s
(\frac{3}{4}+s)_{(p-1)/2+s}^2}{(1)_{(p-1)/2+s}(1)_s(\frac{1}{2})_{(p-1)/2-s}}.
\end{align*}
\end{cor}

Recall that the basic hypergeometric series ${}_{r+1}\phi_r$ is defined by
\[
{}_{r+1}\phi_r\left[\begin{array}{r}
a_1,a_2,\dots,a_{r+1}\\
b_1,b_2,\dots,b_r
\end{array};q,z\right]
=\sum_{k=0}^{\infty}
\frac{(a_1,a_2,\dots,a_{r+1};q)_k}{(q,b_1,b_2,\dots,b_r;q)_k}\,z^k.
\]
The $q$-Pfaff-Saalsch\"utz summation formula (see \cite[Appendix (II.12)]{GR}) may be expressed as follows:
\begin{equation}\label{eq:Saalschutz}
{}_3\phi_2\left[\begin{array}{c}
q^{-n}, a, b \\
c, q^{1-n}ab/c
\end{array}; q, q\right]=
\frac{(c/a,\, c/b; q)_n}{(c,\, c/ab; q)_n}.
\end{equation}

\section{Proof of Theorem \ref{thm1}}
In order to establish Theorem \ref{thm1}, we need the following two lemmas.

\begin{lem} Let $n$ and s be positive integers with $n \equiv 1 \pmod 4$ and $s\leq (n-1)/4$. Then, modulo $(a-q^n)(1-aq^n)$,
\begin{align}
&\sum_{k=s}^{n-s-1}
\frac{(aq,q/a,q^2/b^2;q^4)_k q^{4k}}{(q^4;q^4)_{k-s}(q^4;q^4)_{k+s}(q^4/b^2;q^4)_k}\nonumber\\&
\quad\equiv \frac{(aq,q/a,q^2/b^2;q^4)_s(q^2,b^2q^{2+4s};q^4)_{(n-1)/4-s}q^{4s}}{(q^4;q^4)_{(n-1)/4+s}
(q^4/b^2;q^4)_{(n-1)/4}}
\biggl(\frac{q^{4s+2}}{b^2}\biggr)^{(n-1)/4-s}.\label{eq:2.1}
\end{align}
\end{lem}

\begin{proof}
  For $a = q^{-n}$ or $a = q^{n}$, the left-hand side of \eqref{eq:2.1} is equal to
\begin{align}
&\sum_{k=s}^{n-s-1}\frac{(q^{1+n},q^{1-n},q^2/b^2;q^4)_kq^{4k}}{(q^4;q^4)_{k-s}(q^4;q^4)_{k+s}(q^4/b^2;q^4)_k}\nonumber\\
&\quad=\sum_{k=0}^{n-2s-1}\frac{(q^{1+n},q^{1-n},q^2/b^2\dot{};q^4)_{k+s}q^{4(k+s)}}
{(q^4;q^4)_{k}(q^4;q^4)_{k+2s}(q^4/b^2;q^4)_{k+s}}\nonumber\\
&\quad=\frac{(q^{1+n},q^{1-n},q^2/b^2;q^4)_sq^{4s}}{(q^4;q^4)_{2s}(q^4/b^2;q^4)_s}
{}_3\phi_2\biggl[\begin{array}{r}
                 q^{1+n+4s},q^{1-n+4s},q^{2+4s}/b^2\\ q^{4+8s},q^{4+4s}/b^2
                 \end{array};q^4,q^4\biggr].\label{eq:2.2}
\end{align}
By virtue of \eqref{eq:Saalschutz}, we may simplify the right-hand side  of \eqref{eq:2.2} to
\begin{align*}&\frac{(q^{1+n},q^{1-n},q^2/b^2;q^4)_sq^{4s}}{(q^4;q^4)_{2s}(q^4/b^2;q^4)_s}
\frac{(q^{3-n+4s},b^2q^{2+4s};q^4)_{(n-1)/4-s}}{(q^{4+8s},b^2q^{1-n};q^4)_{(n-1)/4-s}}\\
&=\frac{(q^{1+n},q^{1-n},q^2/b^2;q^4)_s(q^2,b^2q^{2+4s};q^4)_{(n-1)/4-s}q^{4s}}{(q^4;q^4)_{(n-1)/4+s}(q^4/b^2;q^4)_{(n-1)/4}}
\biggl(\frac{q^{4s+2}}{b^2}\biggr)^{(n-1)/4-s},
\end{align*}
which coincides with the right-hand side of \eqref{eq:2.1} when $a = q^{-n}$ or $a = q^n$. Therefore, the $q$-congruence \eqref{eq:2.1} is valid modulo $1 - a q^n$ and $a - q^n$. As $1 - a q^n$ and $a - q^n$ are coprime as polynomials in $q$, the proof is finished.
\end{proof}

\begin{lem} Let $n$ and s be positive integers with $n \equiv 1 \pmod 4$ and $s\leq (n-1)/2$. Then, modulo $b-q^n$,
\begin{align}
&\sum_{k=s}^{n-s-1}
\frac{(aq,q/a,q^2/b^2;q^4)_k q^{4k}}{(q^4;q^4)_{k-s}(q^4;q^4)_{k+s}(q^4/b^2;q^4)_k}\nonumber\\&
\quad\equiv \frac{(aq,q/a,q^2/b^2;q^4)_{s}(q^{4s+3}/a,aq^{4s+3};q^4)_{(n-1)/2-s} q^{4s}}{(q^4;q^4)_{(n-1)/2+s}(q^4/b^2;q^4)_{s}(q^2;q^4)_{(n-1)/2-s}}.\label{eq:2.3}
\end{align}
\end{lem}

\begin{proof}
 For $b = q^n$, the left-hand side of \eqref{eq:2.3} equals
 \begin{align}
 &\sum_{k=s}^{n-s-1}
\frac{(aq,q/a,q^{2-2n};q^4)_k q^{4k}}{(q^4;q^4)_{k-s}(q^4;q^4)_{k+s}(q^{4-2n};q^4)_k}\nonumber\\
&\quad=\sum_{k=0}^{n-2s-1}
\frac{(aq,q/a,q^{2-2n};q^4)_{k+s} q^{4(k+s)}}{(q^4;q^4)_{k}(q^4;q^4)_{k+2s}(q^{4-2n};q^4)_{k+s}}\nonumber\\
&\quad=\frac{(aq,q/a,q^{2-2n};q^4)_{s} q^{4s}}{(q^4;q^4)_{2s}(q^{4-2n};q^4)_{s}}{}_3\phi_2\biggl[\begin{array}{r}
                 aq^{4s+1},q^{4s+1}/a,q^{2-2n+4s}\\ q^{4+8s},q^{4-2n+4s}
                 \end{array};q^4,q^4\biggr].\label{eq:2.4}
 \end{align}
With the help of \eqref{eq:Saalschutz}, we may simplify the right-hand side of \eqref{eq:2.4} to
$$
\frac{(aq,q/a,q^{2-2n};q^4)_{s} q^{4s}}{(q^4;q^4)_{2s}(q^{4-2n};q^4)_{s}}
\frac{(q^{4s+3}/a,aq^{4s+3};q^4)_{(n-1)/2-s}}{(q^2,q^{4+8s};q^4)_{(n-1)/2-s}},
$$
which coincides with the right-hand side of \eqref{eq:2.3} when $b = q^n$. Hence the $q$-congruence \eqref{eq:2.3} follows.
\end{proof}

\begin{proof}[Proof of Theorem \ref{thm1}]
Clearly, $(1-aq^n)(a-q^n)$ and $b-q^n$ are coprime as polynomials in $q$.
From the $q$-congruences
\begin{align*}
 \frac{(b - q^n)(ab-1-a^2+aq^n)}{(a - b)(1 - a b)}
&\equiv 1 \pmod{(1 - a q^n)(a - q^n)}, \\
 \frac{(1 - a q^n)(a - q^n)}{(a- b)(1 - a b)}
&\equiv 1 \pmod{b - q^n},
\end{align*}
an application of the Chinese remainder theorem for coprime polynomials \cite{GuoAdvAppl} yields the following $q$-congruence modulo $(1-aq^n)(a-q^n)(b-q^n)$:
\begin{align}
&\sum_{k=s}^{n-s-1}
\frac{(aq,q/a,q^2/b;q^4)_k q^{4k}}{(q^4;q^4)_{k-s}(q^4;q^4)_{k+s}(q^4/b;q^4)_k}\nonumber\\
&\equiv
\frac{(b - q^n)(ab-1-a^2+aq^n)}{(a - b)(1 - a b)}\nonumber \\
&\quad\times
\frac{(aq,q/a,q^2/b^2;q^4)_s(q^2,b^2q^{2+4s};q^4)_{(n-1)/4-s}q^{4s}}{(q^4;q^4)_{(n-1)/4+s}
(q^4/b^2;q^4)_{(n-1)/4}}
\biggl(\frac{q^{4s+2}}{b^2}\biggr)^{(n-1)/4-s}\nonumber\\
&\quad+ \frac{(1-aq^n)(a-q^n)}{(a-b)(1- ab)}
\frac{(aq,q/a,q^2/b^2;q^4)_{s}(q^{4s+3}/a,aq^{4s+3};q^4)_{(n-1)/2-s} q^{4s}}{(q^4;q^4)_{(n-1)/2+s}(q^4/b^2;q^4)_{s}(q^2;q^4)_{(n-1)/2-s}}.\label{eq:2.5}
\end{align}
Taking $b=1$ in \eqref{eq:2.5} and applying the identity
$$(1-q^n)(1+a^2-a-aq^n)=(1-a)^2+(1-aq^n)(a-q^n),$$
we get the following $q$-congruence: modulo $\Phi_n(q)(1-aq^n)(a-q^n)$,
\begin{align}
&\sum_{k=s}^{n-s-1}
\frac{(aq,q/a,q^2;q^4)_k q^{4k}}{(q^4;q^4)_{k-s}(q^4;q^4)_{k+s}(q^4;q^4)_k}\nonumber\\
&\equiv
\frac{(aq,q/a,q^2;q^4)_s(q^2,q^{2+4s};q^4)_{(n-1)/4-s}q^{4s+(4s+2)((n-1)/4-s)}}{(q^4;q^4)_{(n-1)/4+s}
(q^4;q^4)_{(n-1)/4}}\nonumber \\
&\quad+\frac{(1-aq^n)(a-q^n)(aq,q/a,q^2;q^4)_sq^{4s}}{(1-a)^2(q^4;q^4)_{s}(q^4;q^4)_{(n-1)/4+s}}
\nonumber\\&\quad\times
\biggl(\frac{(q^{4s+3},q^{4s+3};q^4)_{(n-1)/2-s} }{(q^{3+4s};q^4)_{(n-1)/4}(q^2;q^4)_{(n-1)/2-s}}
-\frac{(q^{4s+3}/a,aq^{4s+3};q^4)_{(n-1)/2-s} }{(q^{3+4s};q^4)_{(n-1)/4}(q^2;q^4)_{(n-1)/2-s}}\biggr).\label{eq:2.6}
\end{align}
Here we have employed the $q$-congruences
\begin{align}
q^{(4s+2)((n-1)/4-s)}\frac{(q^2;q^4)_{(n-1)/4-s}}{(q^4;q^4)_{(n-1)/4}}\nonumber
&=q^{(4s+2)((n-1)/4-s)}\frac{(q^2;q^4)_{(n-1)/4-s}}{(q^4;q^4)_{s}(q^{4s+4})_{(n-1)/4-s}}\\
&=\frac{(q^{3-n+4s};q^4)_{(n-1)/4-s}}{(q^4;q^4)_{s}(q^{1-n};q^4)_{(n-1)/4-s}}\nonumber\\
&\equiv \frac{(q^{3+4s};q^4)_{(n-1)/4-s}}{(q^4;q^4)_{s}(q;q^4)_{(n-1)/4-s}}\pmod{\Phi_n(q)},\label{eq:2.7}
\end{align}
and
\begin{equation}\label{eq:2.8}\frac{(q^{3+4s},q^{2+4s};q^4)_{(n-1)/4-s}}{(q;q^4)_{(n-1)/4-s}}
\equiv \frac{(q^{4s+3},q^{4s+3};q^4)_{(n-1)/2-s} }{(q^{3+4s};q^4)_{(n-1)/4}(q^2;q^4)_{(n-1)/2-s}}\pmod{\Phi_n(q)}
\end{equation}
in the last step.

By the L'H\^{o}pital rule, we get
\begin{align*}
\lim_{a\to 1} &\frac{(1 - aq^n)(a - q^n)}{(1 - a)^2} ( (q^{4s+3}, q^{4s+3}; q^4)_{(n-1)/2-s} - (q^{4s+3}/a, aq^{4s+3}; q^4)_{(n-1)/2-s} ) \\
&= [n]^2 (q^{4s+3}, q^{4s+3}; q^4)_{(n-1)/2-s} \sum_{j=1}^{(n-1)/2-s} \frac{q^{4s-1+4j}}{[4s - 1+4j]^2}.
\end{align*}
Letting $a\to 1$ in \eqref{eq:2.6} and applying the above limit, we obtain the following result: modulo $\Phi_n(q)^3$,
\begin{align*}
&\sum_{k=s}^{n-s-1}
\frac{(q,q^4)_k^2(q^2;q^4)_k q^{4k}}{(q^4;q^4)_{k-s}(q^4;q^4)_{k+s}(q^4;q^4)_k}\nonumber\\
&\equiv \frac{(q;q^4)_s^2(q^2;q^4)_s(q^2,q^{2+4s};q^4)_{(n-1)/4-s}q^{4s+(4s+2)((n-1)/4-s)}}{(q^4;q^4)_{(n-1)/4+s}
(q^4;q^4)_{(n-1)/4}}\nonumber \\
&\quad+\frac{[n]^2(q;q^4)_s^2(q^2;q^4)_s(q^{4s+3}; q^4)_{(n-1)/2-s}^2q^{4s}}
{(q^4;q^4)_{s}(q^4;q^4)_{(n-1)/4+s}(q^{3+4s};q^4)_{(n-1)/4}(q^2;q^4)_{(n-1)/2-s}}\sum_{j=1}^{(n-1)/2-s} \frac{q^{4s-1+4j}}{[4s - 1+4j]^2}.
\end{align*}
Upon substituting \eqref{eq:2.7} and \eqref{eq:2.8} into the above $q$-congruence and noting the coprimality between \(\Phi_n(q)\) and the denominator of
$\sum_{j=1}^{(n-1)/2-s} \frac{q^{4s-1+4j}}{[4s - 1+4j]^2}$, the proof of the theorem is complete.
\end{proof}

\section{Proof of Theorem \ref{thm2}}

Observe that $n\equiv 3\pmod 4$ and $s\leq (n-3)/4$. Similarly to the proof of Theorem \ref{thm1}, we can prove the following congruence: modulo $(a-q^n)(1-aq^n)(b-q^n)$,
\begin{align}
&\sum_{k=s}^{n-s-1}
\frac{(aq,q/a,q^2/b^2;q^4)_k q^{4k}}{(q^4;q^4)_{k-s}(q^4;q^4)_{k+s}(q^4/b^2;q^4)_k}\nonumber\\&
\quad \equiv \frac{(b - q^n)(ab-1-a^2+aq^n)}{(a - b)(1 - a b)}\nonumber\\
&\quad\quad\times \frac{(a^3q,q/a^3,q^2/b^2;q^4)_{s} (q^2,b^2q^{2+4s};q^4)_{(3n-1)/4-s}q^{4s}}
{(q^4;q^4)_{(3n-1)/4+s}(q^4/b^2;q^4)_{(3n-1)/4}}
\biggl(\frac{q^{4s+2}}{b^2}\biggr)^{(3n-1)/4-s}\nonumber\\&\quad\quad
+\frac{(1 - a q^n)(a - q^n)}{(a- b)(1 - a b)}\frac{(a^3q,q/a^3,q^2/b^2;q^4)_{s} q^{4s}}{(q^4;q^4)_{(n-1)/2+s}(q^4/b^2;q^4)_s}\nonumber\\&\quad\quad\times
\frac{(q^{3+4s}/a^3,a^3q^{3+4s};q^4)_{(n-1)/2-s}}{(q^2;q^4)_{(n-1)/2-s}}.\label{eq:3.3}
\end{align}
Then, setting $b=1$ in \eqref{eq:3.3}, we obtain the following result: modulo, $\Phi_n(q)(a-q^n)(1-aq^n)$,
\begin{align}
&\sum_{k=s}^{n-s-1}
\frac{(aq,q/a,q^2;q^4)_k q^{4k}}{(q^4;q^4)_{k-s}(q^4;q^4)_{k+s}(q^4;q^4)_k}\nonumber\\&
\quad \equiv \frac{(a^3q,q/a^3,q^2;q^4)_{s} (q^2,q^{2+4s};q^4)_{(3n-1)/4-s}q^{4s+(4s+2)((3n-1)/4-s)}}
{(q^4;q^4)_{(3n-1)/4+s}(q^4;q^4)_{(3n-1)/4}}
\nonumber\\&\quad\quad
+\frac{(1 - a q^n)(a - q^n)(a^3q,q/a^3,q^2;q^4)_{s} q^{4s}}{(1 - a)^2(q^4;q^4)_{(n-1)/2+s}}\nonumber\\
&\quad\quad\times\bigg(\frac{(q^{3+4s},q^{3+4s};q^4)_{(n-1)/2-s}}{(q^4;q^4)_s(q^2;q^4)_{(n-1)/2-s}}
-\frac{(q^{3+4s}/a^3,a^3q^{3+4s};q^4)_{(n-1)/2-s}}{(q^4;q^4)_s(q^2;q^4)_{(n-1)/2-s}}\bigg)
.\label{eq:3.4}
\end{align}
where we have used the fact that
\begin{equation}\label{eq:3.5}
\frac{q^{(4s+2)((3n-1)/4-s)}
(q^2,q^{2+4s};q^4)_{(3n-1)/4-s}}{(q^{2n+2+4s};q^4)_{(n+1)/4}(q^4;q^4)_{(3n-1)/4}}\equiv \frac{(q^{3+4s},q^{3+4s};q^4)_{(n-1)/2-s}}{(q^4;q^4)_s(q^2;q^4)_{(n-1)/2-s}}\pmod{\Phi_n(q)}.
\end{equation}
Letting $a\to 1$ in \eqref{eq:3.4} and applying the L'H\^{o}pital rule, we obtain the
following $q$-supercongruence: modulo $\Phi_n(q)^3$,

\begin{align*}
&\sum_{k=s}^{n-s-1}
\frac{(q;q^4)_k^2(q^2;q^4)_k q^{4k}}{(q^4;q^4)_{k-s}(q^4;q^4)_{k+s}(q^4;q^4)_k}\\&
\quad \equiv\frac{(q;q^4)_s^2(q^2;q^4)_{s} (q^2,q^{2+4s};q^4)_{(3n-1)/4-s}q^{4s+(4s+2)((3n-1)/4-s)}}
{(q^4;q^4)_{(3n-1)/4+s}(q^4;q^4)_{(3n-1)/4}}
\nonumber\\&\quad
+9\frac{[n]^2(q;q^4)_s^2(q^2;q^4)_{s}(q^{3+4s};q^4)_{(n-1)/2-s}^2 q^{4s}}{(q^4;q^4)_{(n-1)/2+s}(q^4;q^4)_s(q^2;q^4)_{(n-1)/2-s}}
\sum_{j=1}^{(n-1)/2-s}\frac{q^{4s+4j-1}}{[4s+4j-1]^2}.
\end{align*}

This completes the proof of the theorem with the aid of
$$\frac{[n]^2(q^{3+4s};q^4)_{(n-1)/2-s}^2}{(q^4;q^4)_{(n-1)/2+s}(q^2;q^4)_{(n-1)/2-s}}\equiv 0\pmod{\Phi_n(q)^4}.$$


\end{document}